\documentclass[UTF-8,reqno]{amsart}
\usepackage{amsrefs, amsmath,amsthm,amssymb,enumerate,mathrsfs}
\usepackage{xcolor}
\usepackage[colorlinks=true,  linkcolor=red, citecolor=blue]{hyperref}
\newtheorem{theorem}{Theorem}[section]
\newtheorem{lemma}[theorem]{Lemma}

\newtheorem{proposition}[theorem]{Proposition}

\newtheorem{corollary}[theorem]{Corollary}

\numberwithin{equation}{section}

\begin{document}
\title[]{A class of inverse Hessian quotient flows of compact spacelike hypersurafces in de Sitter space}

\author{Kuicheng Ma}
\address{School of Mathematics and Statistics,
Shandong University of Technology, Zibo 255000, China}
\email{kchm@sdut.edu.cn}

%    General info

%\date{January 1, 2001 and, in revised form, June 22, 2001.}



\begin{abstract}
In this paper, we show the long-time existence and convergence for a class of inverse Hessian quotient flows, which is closely related to the prescribed curvature problem in de Sitter space.
\end{abstract}

\maketitle

%\section*{This is an unnumbered first-level section head}
%This is an example of an unnumbered first-level heading.

%% The correct journal style for \specialsection is all uppercase; a known bug
%% in amsart.cls prevents this, so input must be uppercase until it is fixed.
%\specialsection*{This is a Special Section Head}
%\specialsection*{THIS IS A SPECIAL SECTION HEAD}
%This is an example of a special section head%
%%%%%%%%%%%%%%%%%%%%%%%%%%%%%%%%%%%%%%%%%%%%%%%%%%%%%%%%%%%%%%%%%%%%%%%%
%\footnote{Here is an example of a footnote. Notice that this footnote text is running on so that it can stand as an example of how a footnote with separate paragraphs should be written.
\par
%And here is the beginning of the second paragraph.}%
%%%%%%%%%%%%%%%%%%%%%%%%%%%%%%%%%%%%%%%%%%%%%%%%%%%%%%%%%%%%%%%%%%%%%%%%

\section{Introduction}

Let $\mathbb{S}^n_1$ be the de Sitter space of dimension $(n+1)$, which is characterized as
\begin{align}
(0, +\infty)\times \mathbb{S}^n~\;~ ,~\;~ \bar g=- dr^2+\lambda^2(r)\sigma,\nonumber
\end{align}
where $\lambda(r)=\cosh(r)$ and $(\mathbb{S}^n, \sigma)$ is the standard spherical space. It is easy to check that the globally defined vector field
\begin{align}
\textbf{V}=\lambda(r)\partial_r\nonumber
\end{align}
is conformal Killing with respect to $\bar g$, in the sense that
\begin{align}
\bar\nabla \textbf{V}=\lambda'(r)~\mathcal{I},
\end{align}
where $\lambda'(r)=\sinh(r)$ is the derivative of $\lambda$ and $\mathcal{I}$ is the identity transformation.

Let $r: \mathbb{S}^n\rightarrow (0, +\infty)$ be a smooth function, the embedding
\begin{align}
\big\{\big(\, r(\theta), \theta \,\big)\,~| \,~ \theta\in\mathbb{S}^n\big\} \hookrightarrow \mathbb{S}^n_1\nonumber
\end{align}
is said to be spacelike if the induced structure is a Riemannian one. In this paper, we are mainly concerned with flow of such kind of compact spacelike hypersurface. With respect to the future-directed timelike unit normal $\nu$, we can define further the generalized support function
\begin{align}
u=-\bar g(\textbf{V},\nu),\nonumber
\end{align}
and the second fundamental form or the Weingarten transformation $\mathcal{W}=\bar\nabla\nu$, whose eigenvalues are well known as principal curvatures. Here and in the sequel, let $k\in \{1,\cdots, n\}$ be an integer, and let $H_k$ be the $k$-th normalized elementary symmetric polynomials in principal curvatures. For convenience, let $H_0\equiv 1$. One spacelike hypersurface is said to be $k$-convex if along which $H_k>0$ everywhere. In particular, $1$-convex and $n$-convex are usually referred to as strictly mean convex and strictly convex, respectively. Coordinate slices are compact spaclike strictly convex hypersurfaces with defining function constant. Furthermore, coordinate slices are umbilical with all principal curvatures are equal to $\lambda'\lambda^{-1}$.

In this paper, we study the long-time existence and convergence of the flow
\begin{align}\label{FH}
\frac{\partial}{\partial t}X=\textbf{V}-\frac{(\lambda')^{\delta} u^\beta}{ F^\alpha} \nu,
\end{align}
starting from some compact spacelike $k$-convex hypersurface in de Sitter space $\mathbb{S}^n_1$, where $F=H_k/H_{k-1}$ is the Hessian quotient and $\alpha\in (0,+\infty)$ is some constant, while
\begin{align}
\beta\in  (1+\alpha, +\infty) ~\;~ \text{and} ~\;~ \delta\in [1+\alpha, +\infty)\nonumber
\end{align}
are as well constants. Our main result is formulated in the following theorem.
\begin{theorem}\label{MT}
Under the assumption over the parameters $\alpha, \beta$ and $\delta$, flow \eqref{FH}, with initial value some compact $k$-convex spacelike hypersurface in de Sitter space $\mathbb{S}^n_1$, exists for any positive time and it converges to some coordinate slice.
\end{theorem}

Our motivation to study flow \eqref{FH} originates from its close relationship with the rigidity of solutions to the prescribed curvature problems in de Sitter space $\mathbb{S}^n_1$. As a corollary we can answer the following prescribed curvature problem.
\begin{corollary}
Among all compact spacelike $k$-convex hypersurfaces embedded in de Sitter space $\mathbb{S}^n_1$,  the prescribed curvature problem
\begin{align}
(H_k/H_{k-1})^\alpha= (\lambda')^\delta u^{\beta-1}\nonumber
\end{align}
admits only the coordinate slice $\{r_0\}\times \mathbb{S}^n\subset\mathbb{S}^n_1$ as its solution, where $r_0>0$ is determined by
\begin{align}
\big[\lambda(r_0)\big]^{\beta+\alpha-1} \big[\lambda'(r_0)\big]^{\delta-\alpha}=1.\nonumber
\end{align}
\end{corollary}
It is worth to pointing out that flow \eqref{FH} is equivalent to
\begin{align}\label{FH-1}
\frac{\partial}{\partial t} X=\bigg( u-\frac{(\lambda')^\delta  u^\beta}{F^\alpha}\bigg)\nu,
\end{align}
up to some tangential diffeomorphism. In the case where $k=1$, $\alpha=\delta=1$ and $\beta=0$, the long-time existence and convergence of flow \eqref{FH-1} was extensively studied by Scheuer in \cite{JS} to establish the Minkowski inequality for strictly mean convex spacelike hypersurface in $\mathbb{S}^n_1$. As a byproduct, it was shown that out of all compact spacelike $1$-convex hypersurfaces in de Sitter space, only coordinate slices be solutions to the prescribed curvature problem
\begin{align}\label{pmc}
H_1=\lambda' u^{-1}.
\end{align}
In fact, every coordinate slice in $\mathbb{S}^n_1$ solves \eqref{pmc}, in other words, no uniqueness is available to equation \eqref{pmc}. Comparing with the main theorem shown in \cite{JS}, our assumption over parameters in Theorem \ref{MT} seems to be just sufficient to the existence and convergence of flow \eqref{FH}, at least for the case where $k=1$. However, progress is still made in extending the study of flow from $F=H_1$ to the whole family of Hessian quotients. Recently in \cite{BIS}, the authors investigated as well the behaviors of compact spacelike strictly convex hypersurfaces flow in $\mathbb{S}^n_1$, with speed depending on Hessian quotient. More precisely, they showed that for any real number $q<0$, there exists some $0<c<1$ such that the equation
\begin{align}\label{phq}
H_k/H_{k-1}=c u^{1-q}
\end{align}
admits a strictly convex solution, without rigidity result being claimed there for solutions to \eqref{phq}. But in this paper, weaker convexity is assumed and the rigidity of solution is addressed. And notice that both $1-q$ and $(\beta-1)/\alpha$ are larger than $1$ under respective assumptions $q\in (-\infty, 0)$ and $\beta\in(1+\alpha,+\infty)$. As a matter of fact, some function in the unit normal vector field, with constant ones as particular examples, is also admitted into their speed, if the corresponding structural condition is meet.

In Euclidean space $\mathbb{R}^{n+1}$, a longstanding problem is the existence of the $k$-convex hypersurface $X$ such that
\begin{align}\label{PCP}
H_k(X)=f(X,\nu(X)),
\end{align}
where $X$ and $\nu(X)$ are respectively the position vector and the unit outward normal vector field. In the case where
\begin{align}
f(X,\nu(X))= u\,\phi(X),\nonumber
\end{align}
equation \eqref{PCP} is closely related to the prescribed curvature measure problem. One can find related results concerning these problems and their generalizations to other Riemannian space forms in \cite{CNS,Ch,LT,RW19, RW23,SX,JY,FY,FY-2} and references therein. See \cite{GG,GLL,GLM,GRW} for solvability of equation \eqref{PCP} under stronger convexity assumption. Under several structural assumptions on the positive prescription $f=f(X, u)$, problem \eqref{PCP} was addressed in $\mathbb{S}^n_1$ by Ballesteros-Ch\'ave, Klingenberg and Lambert \cite{CKL}. All these results stated above were obtained using elliptic method, where the $C^2$ estimate plays an important role.

Recall that the standard Riemannian space forms $\mathbb{R}^{n+1}$, $\mathbb{S}^{n+1}$ and $\mathbb{H}^{n+1}$ can be recovered as the warped products
\begin{align}
(a,b)\times \mathbb{S}^n~\;~,~\;~ dr^2+\vartheta^2(r)\sigma,\nonumber
\end{align}
with $[(a,b)\, ; \, \vartheta(r)]$ chosen as $[(0,+\infty)\,; \, r]$, $[(0,\pi/2)\,;\, \sin(r)]$ and $[(0,+\infty)\,;\,\sinh(r)]$, respectively. Began with Huisken's pioneering work in 1984, researches over flows of closed hypersurfaces, in various ambient spaces, or with various speeds, or under various assumptions over the convexity of the initial value, have contributed a lot in establishing optimal geometric inequalities and in solving the prescribed curvature problems. In \cite{GL}, Guan and Li introduced the so-called locally constrained mean curvature flow
\begin{align}\label{gl}
\frac{\partial}{\partial t} X=(\vartheta'-uH_1)\nu,
\end{align}
whose speed depends on both the mean curvature and other lower order local terms. See also \cite{HLW}, \cite{ScX} and \cite{HL} for generalizations of \eqref{gl} and their applications in establishing geometric inequalities. In \cite{LSW}, Li, Sheng and Wang investigated the behaviors of the flow
\begin{align}\label{LSW}
\frac{\partial}{\partial t} X=-f(\nu)\, \vartheta^\alpha K \nu
\end{align}
where $\alpha\in\mathbb{R}$ is a constant, $\nu$ is the Gauss map and $K=H_n$ is the Gauss curvature of the strictly convex embedding $X$ and $f$ is some smooth positive function on $\mathbb{S}^n$. As an application, they provide a new proof in the smooth category for the classical Alexandrov problem, which quests for the existence of closed convex hypersurfaces with prescribed volume element of the Gauss image in the Euclidean space $\mathbb{R}^{n+1}$. Later, similar results were obtained in \cite{LSW-2} by the same authors in case the Gauss curvature $K$ in flow \eqref{LSW} being replaced with $H_k$ for general $k$. More recently, Li and Zhang \cite{LZh} solved the Alexandrov problem in hyperbolic space $\mathbb{H}^{n+1}$ by considering the flow
\begin{align}
\frac{\partial}{\partial t} X=- f(\nu) \vartheta^\alpha \, K \nu+\textbf{V}.\nonumber
\end{align}
See \cite{FH} for similar result. On the other hand, M. Ivaki considered in \cite{Ivaki-1} and \cite{Ivaki-2} the expanding flows
\begin{align}\label{Iva}
\frac{\partial}{\partial t}X=f(\nu)u^{2-p}(H_{n-k}/H_n)\nu ~\;~ (k=\{1,\cdots,n\})
\end{align}
of compact strictly convex hypersurface in Euclidean space, where $p\in\mathbb{R}$ is some constant. Flow \eqref{Iva} is closely related with the well-known $L_p$-Christoffel-Minkowski problem
\begin{align}
f(\nu) u^{1-p} H_k([D^2u+u\sigma])=\text{constant},\nonumber
\end{align}
which is of considerable interest in convex geometry. Notice that for a strictly convex hypersurface in Euclidean space, eigenvalues of the matrix $[D^2u+u\sigma]$ are pricipal radii, or reciprocals of principal curvatures. See also \cite{DL} for similar flows. But less attentions are lead to flows of compact spacelike hypersurface in Lorentzian spaces. In \cite{EH}, Ecker and Huisken solved the prescribed mean curvature problem in cosmological spacetimes using parabolic method, see \cite{Ger} and \cite{Ger-2} respectively for the prescribed scalar curvature and prescribed Weingarten curvature problem in Lorentzian manifold.

The rest of this paper is organized as follows. In Section \ref{Pre}, we collect the local expressions of geometric quantities and fundamental formulae on compact spacelike hypersurface. Besides, several key inequalities concerning the Hessian quotient are recalled and the uniform $C^0$ estimate is derived; In Section \ref{ELE}, we compute the evolution equations for important geometric quantities along flow \eqref{FH} and derive the uniform gradient estimate as well as the uniform lower and upper bounds for the Hessian quotient by applying the classical maximum principle to suitable auxiliary functions; In Section \ref{CE}, we derive the uniform curvature estimate in which the assumption $\beta\in (1+\alpha, +\infty)$ plays an great role as well as the convergence using the argument applied in the proof of  Theorem 1.5 in \cite{JS-1}.

\section{Preliminaries and $C^0$ estimate}\label{Pre}
Along the smooth embedding
\begin{align}
\big\{(r(\theta), \theta)~|~\theta\in\mathbb{S}^n\big\}\hookrightarrow \mathbb{S}^n_1,\nonumber
\end{align}
the induced structure $g$ can be expressed locally as
\begin{align}\label{isr}
g_{ij}=\lambda^2\sigma_{ij}-r_ir_j,
\end{align}
which is positive definite or Riemannian if and only if
\begin{align}
1-\lambda^{-2} |Dr|^2>0,\nonumber
\end{align}
here and in the sequel, $D$ is the Levi-Civita connection uniquely determined by the spherical metric and
\begin{align}
|Dr|^2=\sigma (Dr, Dr).\nonumber
\end{align}
Such an embedding is said to be spacelike and for which let
\begin{align}
\upsilon=\sqrt{1-\lambda^{-2} |Dr|^2}.\nonumber
\end{align}
It follows that the matrix corresponding to the inverse of \eqref{isr} is with components
\begin{align}
g^{ij}=\lambda^{-2}\bigg(\sigma^{ij}+\frac{r^i r^j}{\lambda^2\upsilon^2}\bigg),
\end{align}
where $r^i=\sigma^{il}r_l$ and the Einstein summation convention is adopted here and in the sequel. Indeed,
\begin{align}
||\nabla r||^2=g(\nabla r, \nabla r)=\frac{1}{\upsilon^2}-1,\nonumber
\end{align}
and consequently
\begin{align}
||\nabla\lambda'||^2=u^2-\lambda^2.\nonumber
\end{align}
Let $\bar\nabla$ and $\nabla$ be connections determined respectively by $\bar g$ and $g$, and let
\begin{align}
\nu=\frac{1}{\upsilon} (\partial_r+\lambda^{-2} Dr)
\end{align}
be the future-directed timelike unit normal along the spacelike embedding. By definition, the support function
\begin{align}
u=\frac{\lambda}{\upsilon}\nonumber
\end{align}
is naturally bounded from below by the lower bound of $\lambda$. With respect to such an normal vector field, the second fundamental form $h$ is defined for any pair of tangential vector fields $U, W$ via the Gauss formula
\begin{align}\label{gf}
\bar\nabla_U W=\nabla_U W+h(U, W)\nu,
\end{align}
here and in the sequel, we do never distinguish a tangential vector field from its push-forward. Now the second fundamental for $h$ assigns to each point a matrix with components
\begin{align}\label{sff}
h_{ij}=\frac{1}{\upsilon}(r_{,\, ij}+\lambda\lambda'\sigma_{ij}-2\lambda^{-1}\lambda'r_ir_j),
\end{align}
where the Hessian $r_{,ij}$ is with respect to $\sigma$. By virtue of \eqref{isr}, there holds
\begin{align}
\upsilon^2r_{;ij}=r_{,ij}-2\lambda^{-1}\lambda' r_i r_j+\lambda\lambda' (1-\upsilon^2)\sigma_{ij},\nonumber
\end{align}
here the Hessian $r_{;ij}$ is with respect to $g$. As a consequence, the second fundamental form $h$ obtains its another local expression
\begin{align}
h_{ij}=\upsilon(r_{;\, ij}+\lambda\lambda'\sigma_{ij}),\nonumber
\end{align}
from which it follows immediately that
\begin{align}\label{hord}
(\lambda')_{;ij}=uh_{ij}-\lambda' g_{ij}.
\end{align}

Define the Weingarten transformation $\mathcal{W}$ as
\begin{align}
g(\mathcal{W}(U), W)=h(U, W).\nonumber
\end{align}
Due to the conformal Killing property of the global vector field $\textbf{V}$, there holds
\begin{align}
\nabla u=\mathcal{W}(\nabla\lambda'),\nonumber
\end{align}
here the relation $\bar\nabla\lambda'=-\textbf{V}$ is involved. And the Hessian of the support function
\begin{align}\label{hos}
u_{;ij}=-\lambda' h_{ij}+g(\nabla\lambda', \nabla h_{ij})+u h_i^l h_{lj}.
\end{align}

From taking covariant derivatives on both sides of \eqref{gf}, it yields that
\begin{align}
\bar\nabla_Y\bar\nabla_U W=\nabla_Y\nabla_U W + h(Y, \nabla_U W)\nu+Y \big[h(U, W)\big]\nu+ h(U, W)\mathcal{W}(Y),\nonumber
\end{align}
for tangential vector fields $Y$, $U$ and $W$, and then
\begin{align}\label{rct}
\bar R(Y, U)W&=R(Y, U) W+h(U, W)\mathcal{W}(Y)-h(Y, W)\mathcal{W}(U)\nonumber\\
&+\big[(\nabla_Y h)(U, W)-(\nabla_U h)(Y, W)\big]\nu,
\end{align}
where the Riemann curvature tensor with respect to the metric $g$ and the covariant derivative of the second fundamental form $h$ are defined respectively as
\begin{align}
R(Y, U)W=\nabla_Y\nabla_U W-\nabla_U\nabla_Y W-\nabla_{[Y, U]} W,\nonumber
\end{align}
and
\begin{align}
(\nabla_Y h)(U, W)=Y\big[ h(U, W)\big]-h(\nabla_Y U, W)-h(U,\nabla_Y W).\nonumber
\end{align}
Here and in the sequel, the curvature tensor for the ambient structure is defined in the same manner. From contracting \eqref{rct} with either some tangential vector field $Z$, or the normal vector field $\nu$, it follows the Gauss equation
\begin{align}
\bar R(Z,W,Y,U)= R(Z,W,Y,U)+h(U, W) h(Y,Z)-h(Y, W) h(U,Z)\nonumber
\end{align}
or respectively the Codazzi equation
\begin{align}
(\nabla_Y h)(U, W)-(\nabla_U h)(Y, W)=-\bar R(\nu, W, Y, U).\nonumber
\end{align}
Recall that the de Sitter space is of constant sectional curvature $1$, now the Gauss equation and the Codazzi equation can be characterized locally as
\begin{align}\label{ge}
R_{ipjq}=(g_{ij}g_{pq}-g_{iq}g_{jp})-(h_{ij}h_{pq}-h_{iq} h_{jp})
\end{align}
and
\begin{align}\label{ce}
h_{ij;p}=h_{ip;j}
\end{align}
respectively. Notice that there is a huge difference between \eqref{ge} and its Riemannian counterpart. Furthermore, there holds the Ricci identity
\begin{align}\label{ri}
h_{ij;pq}-h_{ij;qp}= h_i^l R_{ljpq}+h_j^l R_{lipq},
\end{align}
which measures the difference when interchanging the orders in which we compute the second order covariant derivatives. And the Simons identity
\begin{align}
h_{ij;pq}-h_{ij;qp}&=h_{ip} g_{jq}-h_{iq} g_{jp}+h_{jp}g_{iq}-h_{jq} g_{ip}\nonumber\\
&+h_i^l h_{lq} h_{jp}-h_i^l h_{lp} h_{jq}+h_j^l h_{lq} h_{ip}-h_j^l h_{lp}h_{iq}\nonumber
\end{align}
follows from substituting \eqref{ge} into \eqref{ri}.

Now we turn attentions to the function $F=H_k/ H_{k-1}$ in principal curvatures. It is usually convenient to consider $F$ as a function in both $g_{pq}$ and $h_{pq}$ and let
\begin{align}
F^{pq}=\frac{\partial F}{\partial h_{pq}} ~\;~ \text{and} ~\;~ F^{pq,rs}=\frac{\partial^2 F}{\partial h_{pq}\partial h_{rs}}.\nonumber
\end{align}
For $l<k\in\{1,\cdots, n\}$, there holds the Newton-MacLaurin inequality
\begin{align}
H_k H_{l-1}\leq H_l H_{k-1}\nonumber
\end{align}
in
\begin{align}
\Gamma_k=\{(\kappa_1,\cdots, \kappa_n)\in \mathbb{R}^n~|~ H_1>0,\cdots,H_k>0\}.\nonumber
\end{align}
It is well known that $F=H_k/H_{k-1}$ is homogeneous of degree one and is concave in $\Gamma_k$, which satisfies
\begin{align}
F(1,\cdots,1)=1~\;~ \text{and}~\;~ \frac{\partial F}{\partial \kappa_i}(\kappa_1,\cdots,\kappa_n)>0\nonumber
\end{align}
for every $i\in \{1,\cdots,n\}$ and every $(\kappa_1,\cdots, \kappa_n)\in \Gamma_k$. Furthermore, it yields from the Newton-MacLaurin inequalities and the concavity of the Hessian quotient that
\begin{align}\label{i1}
\sum_{i=1}^n\frac{\partial F}{\partial \kappa_i}=F^{pq} g_{pq}\in [1, k],
\end{align}
\begin{align}\label{i2}
\sum_{i=1}^n \frac{\partial F}{\partial \kappa_i} \kappa_i^2= F^{pq}h_p^m h_{mq}\geq F^2
\end{align}
while for any symmetric matrix $\eta=[\eta_{pq}]$
\begin{align}
F^{pq, rs}\eta_{pq} \eta_{rs}\leq 0.
\end{align}

In fact, when $k=1$, the normalized mean curvature $F=H_1$ satisfies
\begin{align}\label{ap}
F^{pq}h_p^m h_{mq}\geq H_1F,
\end{align}
which is more sharp than \eqref{i2} and is available to all $k$-Hessian $H_k^{1/k}$, $k\in\{1,\cdots, n\}$, but not to the Hessian quotients $H_k/H_{k-1}$, $k\in\{2,\cdots,n\}$.

Let
\begin{align}
\Gamma_+=\big\{(\kappa_1,\cdots,\kappa_n)~|~\kappa_1>0,\cdots,\kappa_n>0\big\}\nonumber
\end{align}
be the positive cone and obviously $\Gamma_+\subset\Gamma_k$ for every $k\in\{1,\cdots,n\}$ and $\Gamma_+=\Gamma_n$. It is well known that $F=H_k/H_{k-1}$ is inverse concave when restricted to the positive cone $\Gamma_+$.

It turns out that flow \eqref{FH} can be reduced to the second order PDE
\begin{align}
\frac{\partial }{\partial t} r=\lambda-\frac{(\lambda')^\delta  u^\beta \upsilon}{F^\alpha}.\nonumber
\end{align}
On the evolving hypersurface $X(\cdot,t)$, suppose that the radial function $r$ achieves its minimum at some point $p_t$, then principal curvatures there are no less than $\lambda^{-1}\lambda'$, according to \eqref{sff}. As a consequence,
\begin{align}
\frac{d}{dt} r_{\min}\geq \lambda(r_{\min})\big [ 1- \chi(r_{\min})\big],\nonumber
\end{align}
where the homogeneity and the monotonicity of function $F$ is used and
\begin{align}
\chi(r)=[\lambda(r)]^{\alpha+\beta-1} [\lambda'(r)]^{\delta-\alpha}.\nonumber
\end{align}
Notice that under our assumptions over $\alpha, \beta$ and $\delta$, the function $\chi$ is monotone increasing and satisfies
\begin{align}
\lim_{r\rightarrow 0^+} \chi(r)=0 ~\;~ \text{and} ~\;~ \lim_{r\rightarrow +\infty} \chi(r)=+\infty.\nonumber
\end{align}
And consequently, there exists a unique constant $\textbf{c}=\textbf{c}(\alpha, \beta, \delta)>0$ such that $r_{\min}$ shall be no less than $\textbf{c}$ along the considered flow.

Similar argument can be applied to the spatial maximum of the radial function and finally it yields that
\begin{align}
\min~\{ \min r(\cdot, 0), \textbf{c}\}\leq r\leq \max~\{ \max r(\cdot ,0),\textbf{c}\}.\nonumber
\end{align}

\section{Evolution equations and lower order a priori estimates}\label{ELE}
In this section, we derive evolution equations for important geometric quantities and derive the uniform gradient estimate along flow \eqref{FH} first. For convenience, let
\begin{align}
\Phi=\frac{(\lambda')^\delta u^\beta}{F^\alpha}.\nonumber
\end{align}
\begin{lemma}
Along flow \eqref{FH}, the induced metric and its inverse, the unit normal vector field, the second fundamental form and the Weingarten transformation satisfy
\begin{align}
&\frac{\partial}{\partial t} g_{ij}=2(\lambda'g_{ij}-\Phi h_{ij}),~\;~~\;~ \frac{\partial}{\partial t} g^{ij}=-2(\lambda'g^{ij}-\Phi h^{ij}),\nonumber\\
&\frac{\partial}{\partial t} \nu=-\nabla\Phi,\nonumber\\
&\frac{\partial}{\partial t} h_{ij}=(u-\Phi)g_{ij}-\Phi_{;ij}-\Phi h_i^l h_{lj}+\lambda' h_{ij},\nonumber\\
&\frac{\partial}{\partial t}h^i_j=(u-\Phi)\delta^i_j-\Phi^{\; i}_{;\, j}+\Phi h^i_l h^l_j-\lambda' h^i_j.\nonumber
\end{align}
\end{lemma}
\begin{proof} Let $\{e_1, \cdots, e_n\}$ be the natural frame, then
\begin{align}
\frac{\partial }{\partial t} g_{ij}&=\bar g\big(\bar\nabla_{e_i} (\textbf{V}-\Phi\nu), e_j\big)+\bar g\big(e_i, \bar\nabla_{e_j} (\textbf{V}-\Phi\nu)\big)=2(\lambda' g_{ij}-\Phi h_{ij}),\nonumber
\end{align}
where the conformal Killing property is used in obtaining the last equality. As for the inverse of the induced metric, the rule
\begin{align}
\frac{\partial }{\partial t}g^{ij}=-g^{ip}\cdot \bigg(\frac{\partial }{\partial t} g_{pq}\bigg) \cdot g^{jq}\nonumber
\end{align}
is available, noticing that $h^{ij}=g^{ip} g^{jq} h_{pq}$. Since the time-derivative of the unit normal vector field is tangential,
\begin{align}
\frac{\partial}{\partial t} \nu&=-g^{pq}\bar g\big(\nu, \bar\nabla_{e_p} (\textbf{V}-\Phi\nu)\big)=-\nabla\Phi.\nonumber
\end{align}
In computing the time-derivative of the second fundamental form, we may pretend that the chosen frame is the normal one, and then
\begin{align}
\frac{\partial }{\partial t} h_{ij}&=-\bar R (\nu, e_j, \textbf{V}-\Phi\nu, e_i)-\bar g\big(\bar\nabla_{e_i}\bar\nabla_{e_j} (\textbf{V}-\Phi\nu),\nu\big)\nonumber\\
&=(u-\Phi) g_{ij}+\lambda' h_{ij}-\Phi_{;ij}-\Phi h_i^l h_{lj}.\nonumber
\end{align}
\end{proof}

Introduce the operator
\begin{align}
\mathscr{L}=\frac{\partial}{\partial t}\cdot-\alpha\frac{\Phi}{F}F^{pq}\nabla^2_{pq}\cdot+\beta\frac{\Phi}{u}g(\nabla\lambda', \nabla\cdot).\nonumber
\end{align}

\begin{lemma}\label{ees}
Along flow \eqref{FH}, there hold the evolution equations
\begin{align}
\mathscr{L}\lambda'=\lambda^2-(1+\alpha-\beta)u\Phi+\alpha\lambda'\Phi\frac{F^{pq}g_{pq}}{F}-\beta\frac{\lambda^2 \Phi}{u},\nonumber
\end{align}
\begin{align}
\mathscr{L} u=\lambda' u+(\alpha+\delta-1)\lambda'\Phi+\delta\frac{\Phi}{\lambda'}-\delta\frac{u^2}{\lambda'}\Phi-\alpha u\Phi \frac{F^{pq} h_p^m h_{mq}}{F}\nonumber
\end{align}
and
\begin{align}
\mathscr{L} \Phi&=(\alpha+\beta+\delta)\lambda'\Phi+\delta\frac{\Phi}{\lambda'}-\delta\frac{u}{\lambda'}\Phi^2-\beta\frac{\lambda'}{u}\Phi^2\nonumber\\
&-\alpha (u-\Phi)\Phi\frac{F^{pq} g_{pq}}{F}-\alpha\Phi^2\frac{F^{pq} h_p^m h_{mq}}{F}.\nonumber
\end{align}
\end{lemma}
\begin{proof}
On the one hand,
\begin{align}
\frac{\partial }{\partial t} \lambda'&=\bar g (-\textbf{V}, \textbf{V}-\Phi\nu)=\lambda^2-u\Phi,\nonumber\\
\frac{\partial }{\partial t} u&=-\lambda'\bar g (\textbf{V}-\Phi\nu, \nu)+\bar g (\textbf{V}, \nabla\Phi)=\lambda'(u-\Phi)-g(\nabla\lambda',\nabla\Phi),\nonumber\\
\frac{\partial }{\partial t} F&=F_p^q\frac{\partial}{\partial t} h^p_q=(u-\Phi)F^{pq} g_{pq}-F^{pq}\Phi_{;pq}+\Phi F^{pq}h_{pm} h^m_q-\lambda' F,\nonumber
\end{align}
here function $F$ is considered as in Weingarten transformation and $F^{pq}=F_l^q g^{lp}$. As a consequence,
\begin{align}
\frac{\partial}{\partial t} \Phi&=\delta\Phi\frac{\lambda^2-u\Phi}{\lambda'}+\beta\Phi\frac{\lambda'(u-\Phi)-g(\nabla\lambda',\nabla\Phi)}{u}\nonumber\\
&-\alpha\frac{\Phi}{F}\big[(u-\Phi)F^{pq} g_{pq}-F^{pq}\Phi_{;pq}+\Phi F^{pq}h_{pm} h^m_q-\lambda' F\big]\nonumber\\
&=(\alpha+\beta+\delta)\lambda'\Phi+\delta\frac{\Phi}{\lambda'}-\delta\frac{u}{\lambda'}\Phi-\beta\frac{\lambda'}{u}\Phi^2-\beta\frac{\Phi}{u}g(\nabla\lambda',\nabla\Phi)\nonumber\\
&-\alpha (u-\Phi)\Phi\frac{F^{pq} g_{pq}}{F}+\alpha\frac{\Phi}{F}F^{pq}\Phi_{;pq}-\alpha\Phi^2\frac{F^{pq} h_p^m h_{mq}}{F}.\nonumber
\end{align}

On the other hand, due to \eqref{hord} and \eqref{hos}, there hold
\begin{align}
\alpha\frac{\Phi}{F} F^{pq} (\lambda')_{;pq}=\alpha \Phi\bigg(u-\lambda'\frac{F^{pq}g_{pq}}{F}\bigg)\nonumber
\end{align}
and
\begin{align}
\alpha\frac{\Phi}{F} F^{pq} u_{;pq}=-\alpha\lambda'\Phi +\alpha \frac{\Phi}{F} g(\nabla\lambda', \nabla F)+\alpha u\Phi\frac{F^{pq} h_p^m h_{mq}}{F}.\nonumber
\end{align}
Now the desired evolution equations follow.
\end{proof}
\begin{proposition}
Along flow \eqref{FH}, the support function is uniformly bounded and the evolving hypersurface preserves to be spacelike uniformly.
\end{proposition}
\begin{proof}
Due to the uniform $C^0$ estimate derived in the previous section, the support function is now uniformly bounded from below. Hence it suffices to show that the support function is uniformly bounded from above. To this end, we consider the auxiliary function
\begin{align}
\omega=\ln u-\ln\lambda',\nonumber
\end{align}
and it follows from Lemma \ref{ees} the evolution equation
\begin{align}
\mathscr{L}\omega&=-\frac{1}{\lambda'}+(\alpha+\beta+\delta-1)\frac{\lambda'\Phi}{u}+(\beta+\delta)\frac{\Phi}{\lambda' u}-(\beta+\delta-1-\alpha)\frac{u\Phi}{\lambda'}\nonumber\\
&-\alpha\Phi\frac{F^{pq}g_{pq}}{F}-\alpha \Phi \frac{F^{pq}h_p^m h_{mq}}{F}+\alpha\frac{\Phi}{F}F^{pq}\big[(\ln u)_{;p}(\ln u)_{;q}-(\ln\lambda')_{;p}(\ln \lambda')_{;q}\big],\nonumber
\end{align}
where the identity $\lambda^2=1+(\lambda')^2$ is used.

At the point where $\omega$ achieves its global maximum, there holds the inequality
\begin{align}
0\leq &-\frac{1}{\lambda'}+\bigg[(\alpha+\beta+\delta-1)\frac{\lambda'}{u}+(\beta+\delta)\frac{1}{\lambda' u}-(\beta+\delta-1-\alpha)\frac{u}{\lambda'}\bigg]\Phi,\nonumber
\end{align}
according to the maximum principle, where \eqref{i1} and \eqref{i2} are involved. From the inequality above, we can conclude that at the considered point the support function is bounded from above by some constant depending only on $\alpha,\beta,\delta$ and the initial value of the considered flow. Hence the support function is uniformly bounded from above along flow \eqref{FH}, which indicates the preservation of being spacelike uniformly.
\end{proof}

Next we derive along flow \eqref{FH} the uniform lower and upper bounds for $F$, or equivalently for $\Phi$ now.
\begin{proposition}
There exists some constant $C_1$ depending only on $\alpha,\beta,\delta$ and the initial value of the considered flow such that
\begin{align}
F\geq C_1,\nonumber
\end{align}
which implies the preservation of the $k$-convexity along flow \eqref{FH}.
\end{proposition}
\begin{proof}
To obtain a uniform upper bound for $\Phi$, we consider the auxiliary function
\begin{align}
\phi=\ln \Phi-\ln\lambda',\nonumber
\end{align}
and it yields from Lemma \ref{ees} the evolution equation
\begin{align}
\mathscr{L}\phi&=(\delta-1)\frac{1}{\lambda'}+(\alpha+\beta+\delta-1)\lambda'-\alpha \frac{F^{pq}h_p^m h_{mq}}{F} \Phi-\alpha u \frac{F^{pq} g_{pq}}{F} +\beta\frac{\Phi}{\lambda'u}\nonumber\\
&+(1+\alpha-\beta-\delta)\frac{u\Phi}{\lambda'}+\alpha\frac{\Phi}{F} F^{pq}\big[(\ln\Phi)_{;p}(\ln\Phi)_{;q}-(\ln\lambda')_{;p}(\ln\lambda')_{;q}\big].\nonumber
\end{align}

Without loss of generality, we may suppose that $\Phi$ is unbounded at the point where the auxiliary function $\phi$ attains its global maximum. Now the maximum principle indicates that $\nabla\ln\Phi=\nabla\ln\lambda'$, and there holds the inequality
\begin{align}
0&\leq (\delta-1)\frac{1}{\lambda'}+(\alpha+\beta+\delta-1)\lambda'-\alpha \frac{ u}{F} +\beta\frac{1-u^2}{\lambda'u}\Phi+(1+\alpha-\delta)\frac{u\Phi}{\lambda'},\nonumber
\end{align}
where \eqref{i1} and \eqref{i2} are used again. Since $\Phi$ blows up if and only if $F$ approaches to zero, the third term on the right hand side of the inequality above shall approach to $-\infty$, while other terms are either bounded or non-positive since $\delta\in [1+\alpha, +\infty)$ and the support function $u$ is no less than $1$.
\end{proof}
Finally we derive a uniform lower bound for $\Phi$, which prevents $F$ from becoming unbounded along flow \eqref{FH}. To this end, we consider the auxiliary function
\begin{align}
\varphi=\ln u-\ln\Phi,\nonumber
\end{align}
and there holds the evolution equation
\begin{align}
\mathscr{L}\varphi&=\alpha (u-\Phi) \frac{F^{pq} g_{pq}}{F} -\delta\frac{u-\Phi}{\lambda' u}-(\alpha+\beta+\delta-1)\frac{\lambda'(u-\Phi)}{u}\nonumber\\
&+\alpha\frac{\Phi}{F} F^{pq}\big[(\ln u)_{;p}(\ln u)_{;q}-(\ln \Phi)_{;p}(\ln \Phi)_{;q}\big].\nonumber
\end{align}
Suppose that $\Phi$ approaches to zero, or equivalently $F$ goes to $+\infty$, at the point where the auxiliary function $\varphi$ achieves its global maximum. Now the critical point condition, together with the maximum principle, leads to the inequality
\begin{align}
0&\leq \bigg[\alpha  \frac{k}{F} -\delta\frac{1}{\lambda' u}-(\alpha+\beta+\delta-1)\frac{\lambda'}{u}\bigg](u-\Phi),\nonumber
\end{align}
from which we can conclude that $F$ is bounded from above there. More precisely, we showed
\begin{proposition}
There exists some constant $C_2$ depending only on $\alpha,\beta,\delta, k$ and the initial value of the considered flow such that
\begin{align}
F\leq C_2\nonumber
\end{align}
along flow \eqref{FH}.
\end{proposition}
\section{uniform curvature estimate}\label{CE}
In this section, we shall show that the squared norm of the second fundamental form
\begin{align}
|A|^2=g^{ij}h_i^l h_{lj}=\sum_{i=1}^n\kappa_i^2\nonumber
\end{align}
is uniformly bounded along flow \eqref{FH}, which is equivalent to derive a uniform upper bound for the largest principal curvature.

By virtue of \eqref{ge}, \eqref{ce} and \eqref{ri}, or equivalently the Simons identity,
\begin{align}\label{hoF}
F_{;ij}&=F^{pq,rs}h_{pq;i}h_{rs;j}+F^{pq}h_{ij;pq}\nonumber\\
&+Fh_i^l h_{lj}-(F^{pq}h_p^m h_{mq}+F^{pq}g_{pq}) h_{ij}+Fg_{ij}.
\end{align}

Now we are ready to compute the Hessian of $\Phi$. Indeed, its first order derivative
\begin{align}
\Phi_{;i}=\delta\Phi \frac{(\lambda')_{;i}}{\lambda'}+\beta\Phi \frac{u_{;i}}{u}-\alpha\Phi\frac{F_{;i}}{F}.\nonumber
\end{align}
From \eqref{hord}, \eqref{hos} and \eqref{hoF}, it follows further that
\begin{align}\label{hoP}
\Phi_{;ij}&=(\beta-\alpha)\Phi h_i^l h_{lj}+\Phi\bigg(\delta\frac{u }{\lambda'}-\beta \frac{\lambda'}{u}+\alpha \frac{F^{pq}h_p^m h_{mq}}{F}+\alpha \frac{F^{pq}g_{pq}}{F}\bigg)h_{ij}\nonumber\\
&-(\alpha+\delta)\Phi g_{ij}+\Phi\Lambda_{ij}-\alpha\frac{\Phi}{F}F^{pq,rs}h_{pq;i}h_{rs;j}\nonumber\\
&-\alpha\frac{\Phi}{F}F^{pq}h_{ij;pq}+\beta\frac{\Phi}{u}g(\nabla\lambda',\nabla h_{ij}),
\end{align}
where
\begin{align}
&\Lambda_{ij}=\alpha(\alpha+1)(\ln F)_{;i} (\ln F)_{;j}+\delta(\delta-1)(\ln\lambda')_{;i} (\ln\lambda')_{;j}+\beta (\beta-1)(\ln u)_{;i}(\ln u)_{;j}\nonumber\\
&-\alpha \delta \big[(\ln\lambda')_{;i}(\ln F)_{;j}+(\ln\lambda')_{;j}(\ln F)_{;i}\big]-\alpha\beta\big[(\ln u)_{;i} (\ln F)_{;j}+(\ln u)_{;j} (\ln F)_{;i}\big]\nonumber\\
&+\beta \delta \big[(\ln\lambda')_{;i}(\ln u)_{;j}+(\ln\lambda')_{;j}(\ln u)_{;i}\big].\nonumber
\end{align}
\begin{lemma}
Let
\begin{align}
\theta\in \big(\sqrt{\alpha\beta(\beta-1)^{-1}}, \sqrt{\alpha+1}\,\big)\nonumber
\end{align}
be some constant and let
\begin{align}
\xi=\sqrt{(\alpha+1)-\theta^2}~,~\zeta=\frac{\beta-1}{\beta}-\frac{\alpha}{\theta^2}>0~,~\eta=\delta\bigg[\bigg(1-\frac{\alpha}{\xi^2}-\frac{1}{\zeta}\bigg)\delta-1\bigg],\nonumber
\end{align}
then there holds the equality
\begin{align}
\Lambda_{ij}&=\alpha\big(\theta\ln F-\beta\theta^{-1}\ln u\big)_{;i} \big(\theta\ln F-\beta\theta^{-1}\ln u\big)_{;j}\nonumber\\
&+\alpha\big(\xi\ln F-\delta\xi^{-1}\ln\lambda'\big)_{;i}\big(\xi\ln F-\delta\xi^{-1}\ln\lambda'\big)_{;j}\nonumber\\
&+\zeta\ \big(\beta\ln u+\delta\zeta^{-1}\ln\lambda'\big)_{;i} \big(\beta\ln u+\delta\zeta^{-1}\ln\lambda'\big)_{;j}+\eta(\ln\lambda')_{;i} (\ln\lambda')_{;j}.\nonumber
\end{align}
\end{lemma}
Now it follows the evolution equation of the Weingarten transformation.
\begin{proposition}
Along flow \eqref{FH}, the Weingarten transformation evolves as
\begin{align}\label{lpc}
\mathscr{L} h^i_j&=-(\beta-\alpha-1)\Phi h^i_l h^l_j-\Phi\bigg(\delta\frac{u }{\lambda'}+\alpha \frac{F^{pq}h_p^m h_{mq}}{F}+\alpha \frac{F^{pq}g_{pq}}{F}\bigg)h^i_j-\lambda' h^i_j\nonumber\\
&+\beta \frac{\lambda'\Phi}{u} h^i_j+(\alpha+\delta-1)\Phi \delta^i_j+ u \delta^i_j+\alpha\frac{\Phi}{F}F^{pq,rs}h_{pq;}^{\; \; \; \; i}h_{rs;j}-\Phi\Lambda^i_j,
\end{align}
where $\Lambda^i_j= g^{il} \Lambda_{lj}$.
\end{proposition}

Although the largest principal curvature is in general not smooth, we can still estimate it with the help of the trick used in the proof of Proposition 6.1 in \cite{ScX}. More precisely, we define
\begin{align}
\theta=\sup\{h_{ij}\mu^i\mu^j~|~g_{ij}\mu^i\mu^j=1\}\nonumber
\end{align}
and suppose that $\theta$ achieves a maximum at $(t^*, p^*)$, which is unbounded there. Using normal coordinates around $(t^*, p^*)$ with
\begin{align}
g_{ij}=\delta_{ij}, ~\;~h_{ij}=\kappa_i \delta_{ij},~\;~ \kappa_1< \cdots < \kappa_n.\nonumber
\end{align}
Around $(t^*, p^*)$ let $\mu$ be the vector field $(0,\cdots,0,1)$ and define
\begin{align}
\hat\theta=\frac{h_{ij}\mu^i \mu^j}{g_{ij}\mu^i\mu^j},\nonumber
\end{align}
then locally around $(t^*, p^*)$ we have $\hat\theta$ is no larger than $\theta$ and there holds
\begin{align}
\frac{\partial}{\partial t} \hat\theta=\frac{\partial}{\partial t} h^n_n\nonumber
\end{align}
and the spatial derivatives also coincide. Thus at $(t^*, p^*)$ the function $\tilde\theta$ and $h^n_n$ satisfy the same evolution equation, whence it suffices to show that the right hand side of \eqref{lpc} is negative at the point $(t^*, p^*)$. In fact, at the considered point, the right hand side is no more than
\begin{align}
-(\beta-\alpha-1)\Phi (h^n_n)^2+\beta \frac{\lambda'\Phi}{u} h^n_n+(\alpha+\delta-1)\Phi+ u -\Phi\eta ||\nabla\ln\lambda'||^2,\nonumber
\end{align}
which is obviously negative if $h^n_n$ is unbounded. And consequently, we showed
\begin{proposition}
There is some constant $C$ depending only on $\alpha,\beta,\delta, k$ and the initial value such that
\begin{align}
|A|^2\leq C\nonumber
\end{align}
along flow \eqref{FH}
\end{proposition}

Standard PDE theory shall lead us to the long-time existence of flow \eqref{FH} with uniform a priori $C^2$ estimates. We continue to study the convergence of flow \eqref{FH}, using the argument adopted in the proof of Theorem 1.5 in \cite{JS-1}.

Reparameterize the hypersurface via
\begin{align}
\rho(r)=\int\frac{1}{\lambda(r)}\;dr,\nonumber
\end{align}
then the Weingarten transformation can be formulated as
\begin{align}
h^i_j=\frac{1}{\lambda\upsilon}\bigg(\sigma^{ij}+\frac{\rho^i\rho^j}{\upsilon^2}\bigg)\big[\rho_{, ij}+\lambda'(\sigma_{ij}-\rho_i\rho_j)\big],\nonumber
\end{align}
where $\rho_{,ij}$ is the Hessian with respect to the spherical metric and $\upsilon=1-|D\rho|^2$.

As a consequence,
\begin{align}
\frac{\partial }{\partial t}\rho=1-\frac{\lambda^{\beta-1} (\lambda')^\delta \upsilon^{1-\beta}}{F^\alpha}.\nonumber
\end{align}
From the maximum principle, it yields that the oscillation
\begin{align}
(\textbf{osc} \; \rho) (t)=\rho_{\max}(t)- \rho_{\min} (t)\nonumber
\end{align}
satisfies
\begin{align}
\frac{d}{dt} (\textbf{osc} \; \rho) (t)\leq -\bigg[\lambda^{\alpha+\beta-1} (\lambda')^{\delta-\alpha}\bigg] \bigg|^{\rho_{\max}(t)}_{\rho_{\min}(t)}. \nonumber
\end{align}
Obviously, the oscillation is strictly monotone decreasing, unless $\rho$ is constant at some $t>0$, in which case we would be done.

Suppose that
\begin{align}
\lim_{t\rightarrow +\infty} \textbf{osc} \; \rho(t)=\epsilon>0.\nonumber
\end{align}
From the smooth a priori estimates we can define a smooth limit flow (possibly after choosing a subsequence)
\begin{align}
x^i(t,\cdot)=x(t+i, \cdot),\nonumber
\end{align}
and the corresponding function $\rho^i$. Due to the uniform a priori estimates at hands, we can apply Arz\'ela-Ascoli theorem to obtain the smooth convergence of $x^i$ to a limit flow $x^\infty$, which solves the same flow equation \eqref{FH}. By hypothesis, this limit flow has constant oscillation $\epsilon>0$. But there is a contradiction in
\begin{align}
0=\frac{d}{dt} \textbf{osc} \; \rho^{\infty}(t)\leq -\bigg[\lambda^{\alpha+\beta-1} (\lambda')^{\delta-\alpha}\bigg] \bigg|^{\epsilon+\rho^\infty_{\min}(t)}_{\rho^\infty_{\min}(t)}<0.\nonumber
\end{align}
\section{Acknowledgement}
This work was supported by Natural and Science Foundation of Shandong Province (ZR202111230079).

\end{document}